\documentclass[11pt]{article}
\usepackage[margin=1.05in,a4paper]{geometry}
\usepackage{amsmath,amssymb,amsthm}
\newtheorem{thm}{Theorem}[section]
\newtheorem{lem}[thm]{Lemma}
\newtheorem{cor}[thm]{Corollary}
\newtheorem{prop}[thm]{Proposition}
\theoremstyle{remark}
\newtheorem{rem}[thm]{Remark}
\numberwithin{equation}{section}
\newcommand{\C}{\mathcal C}
\newcommand{\R}{\mathcal R}
\newcommand{\Q}{\mathcal Q}
\newcommand{\D}{\mathcal D}
\newcommand{\aff}{School of Mathematics and Statistics, Xi'an Jiaotong University, Xi'an, China}
\newcommand{\claim}[1]{\par\medskip\noindent\textbf{Claim #1.}~}
\allowdisplaybreaks
\title{Minimum degree and critical edges in\\ $k$-factor-critical graphs}
\author{Hongliang Lu\thanks{\aff\ (luhongliang215@sina.com).}\qquad
Xinyue Luo\thanks{\aff\ (luoxinyue115@163.com).}\qquad
Xinxin Ma\thanks{\aff\ (maxinxinzzu@163.com).}}
\date{}
\begin{document}
\makeatletter\def\@fnsymbol#1{\ensuremath{\ifcase#1\or *\or\dagger\or\ddagger\fi}}\makeatother
\maketitle
\begin{abstract}
A graph $G$ is $k$-factor-critical if $G-S$ has a perfect matching for every $k$-subset $S$ of $V(G)$. In this paper, we prove that every minimally $k$-factor-critical graph has minimum degree $k+1$, answering a question of Favaron and Shi. Let $G$ be a $(k+1)$-connected $k$-factor-critical graph of order $n$ such that the deletion of any edge destroys at least one of these two properties. We show that the vertices of degree at least $k+2$ induce a forest. Moreover, if $G$ has $\ell$ vertices of degree $k+1$, then $\ell\ge (kn+2)/(2k+1)$ and $G$ has at least $k(n-2\ell+1)+2$ vertices of degree $k+2$. In particular, the noncubic vertices of a minimal brick induce a forest.
\end{abstract}

\section{Introduction}
We consider finite graphs without loops or multiple edges. Let $k\ge 1$ be an integer and let $G$ be a graph of order $n\ge k+2$. We say that $G$ is \emph{$k$-factor-critical} if $G-S$ has a perfect matching for every $k$-subset $S$ of $V(G)$. Clearly, $n\equiv k\pmod 2$. For $k=1$ and $k=2$, such graphs are called factor-critical graphs and bicritical graphs, respectively. A $k$-factor-critical graph $G$ is \emph{minimally $k$-factor-critical} if $G-e$ is not $k$-factor-critical for any $e\in E(G)$.

Let $G$ be a $k$-factor-critical graph. Then $\delta(G)\ge k+1$. Otherwise, there exist a vertex $v$ and a $k$-set $S\subseteq V(G)\setminus\{v\}$ such that $N_G(v)\subseteq S$. Thus $v$ is isolated in $G-S$, a contradiction. In 1998, Favaron and Shi~\cite{FS} asked whether equality holds for every minimally $k$-factor-critical graph. Zhang, Wang and Lou~\cite{Z} stated this question as Conjecture~2.

Favaron and Shi~\cite{FS} proved the assertion for $k=1$ and for $n-k\in\{2,4,6\}$. Guo and Zhang~\cite{G8,G10} settled the cases $n-k=8$ and $n-k=10$, respectively. For $k=2$, Guo, Wu and Zhang~\cite{GW} proved that every minimal bicritical graph has at least four cubic vertices. The conjecture was also confirmed for claw-free graphs by Guo et al.~\cite{GL}, for planar graphs by Li, Lu and Zhang~\cite{Li} and for triangle-free graphs with $k\ge (n-8)/3$ by Zhao and Mao~\cite{ZM}. In this paper, we prove the following theorem.
\begin{thm}\label{main}
Let $G$ be a minimally $k$-factor-critical graph. Then $\delta(G)=k+1$.
\end{thm}

Let $U_k(G)=\{v\in V(G):d_G(v)\ge k+2\}$. A $k$-cut of $G$ is a set of $k$ vertices whose deletion disconnects $G$. We identify a component with its vertex set. Since every $k$-factor-critical graph is $k$-connected~\cite{F}, Theorem~\ref{main} follows from the following result.
\begin{thm}\label{local}
Let $G$ be a minimally $k$-factor-critical graph and let $U=U_k(G)$.
\begin{itemize}
\item[(i)] If $\kappa(G)\ge k+1$, then $G[U]$ is a forest.
\item[(ii)] If $\kappa(G)=k$, let $T$ be a $k$-cut of $G$ and $F$ a component of $G-T$ such that $|F|$ is minimum over all such pairs $(T,F)$. Then $G[F\cap U]$ is a forest.
\end{itemize}
\end{thm}
\begin{proof}[Proof of Theorem~\ref{main} assuming Theorem~\ref{local}]
Suppose, to the contrary, that $\delta(G)\ge k+2$. Then $U=V(G)$. If $\kappa(G)\ge k+1$, Theorem~\ref{local}(i) implies that $G$ is a forest, a contradiction. Otherwise, choose $T$ and $F$ as in Theorem~\ref{local}(ii). Since $G[F]$ is a forest, there exists a vertex $v\in F$ with $d_{G[F]}(v)\le 1$. Thus $d_G(v)\le 1+|T|=k+1$, a contradiction.
\end{proof}

Let $C$ be a cycle in a $t$-connected graph $G$. Mader~\cite{M} proved that if $G-e$ is not $t$-connected for any $e\in E(C)$, then $C$ contains a vertex of degree $t$ in $G$. For a $(k+1)$-connected $k$-factor-critical graph, we prove the following result, which implies Theorem~\ref{local}(i).
\begin{thm}\label{cycle}
Let $G$ be a $(k+1)$-connected $k$-factor-critical graph. Then every cycle of $G[U_k(G)]$ contains an edge $e$ such that $G-e$ is both $(k+1)$-connected and $k$-factor-critical.
\end{thm}

Let $n_i(G)$ denote the number of vertices of degree $i$ in $G$. Guo et al.~\cite[Theorem~1.6]{GL} proved that if $G$ is a $(k+1)$-connected minimally $k$-factor-critical claw-free graph of order $n$ and $k\ge 2$, then $n_{k+1}(G)\ge (k-1)n/(2k)$. As a consequence of Theorem~\ref{cycle}, we obtain the following bounds.
\begin{thm}\label{degree}
Let $G$ be a $(k+1)$-connected $k$-factor-critical graph of order $n$ such that for each $e\in E(G)$, $G-e$ is either not $(k+1)$-connected or not $k$-factor-critical. Let $\ell=n_{k+1}(G)$. Then
\[
\ell\ge\left\lceil\frac{kn+2}{2k+1}\right\rceil
\quad\text{and}\quad n_{k+2}(G)\ge k(n-2\ell+1)+2.
\]
In particular, $n_{k+2}(G)\ge k+2$ if $\ell\le n/2$, and $n_{k+2}(G)\ge 2$ if $\ell=(n+1)/2$.
\end{thm}

\section{Preliminaries}
For $P\subseteq V(G)$, let $N_G(P)$ denote the set of vertices in $V(G)\setminus P$ adjacent to some vertex of $P$. For disjoint sets $P,Q\subseteq V(G)$, let $e_G(P,Q)$ denote the number of edges between $P$ and $Q$. For a family $\D$ of components disjoint from $X$, write
\[
N_{G,X}(\D)=X\cap N_G\left(\bigcup_{D\in\D}D\right).
\]
Let $o(G)$ denote the number of odd components of $G$. By Tutte's theorem~\cite{T}, $G$ is $k$-factor-critical if and only if
\begin{equation}\label{tutte}
o(G-X)\le |X|-k\qquad (X\subseteq V(G),\ |X|\ge k).
\end{equation}
Indeed, for each $k$-set $S$, apply Tutte's theorem to $G-S$ and put $X=S\cup Z$, where $Z\subseteq V(G)\setminus S$.

Let $G$ be $k$-factor-critical and let $e=uv$ be an edge such that $G-e$ is not $k$-factor-critical. Choose $X_e\subseteq V(G)$ of minimum cardinality subject to $|X_e|\ge k$ and $o(G-e-X_e)>|X_e|-k$. Put $r_e=|X_e|-k$. Since $o(G-e-X_e)\equiv n-|X_e|\equiv r_e\pmod 2$, we have
\[
r_e+2\le o(G-e-X_e)\le o(G-X_e)+2\le r_e+2.
\]
Thus equality holds throughout. It follows that the deletion of $e$ splits an even component of $G-X_e$ into two odd components. Hence
\begin{equation}\label{odd}
X_e\cap\{u,v\}=\emptyset,\qquad o(G-e-X_e)=r_e+2,
\end{equation}
and $u$ and $v$ belong to distinct odd components of $G-e-X_e$. Denote the family of all these odd components by $\C_e$.

\begin{lem}\label{exp}
Let $G$ be a $k$-factor-critical graph. For each edge $e$ such that $G-e$ is not $k$-factor-critical, choose $X_e$ as above. Then the following hold.
\begin{itemize}
\item[(i)] If $e$ and $f$ are distinct such edges with a common end, then $|X_e\cap X_f|\le k-1$.
\item[(ii)] For every nonempty subfamily $\D\subseteq\C_e$,
\begin{equation}\label{neigh}
|N_{G,X_e}(\D)|\ge k+\min\{r_e,|\D|\}.
\end{equation}
\end{itemize}
\end{lem}
\begin{proof}
Let $X=X_e$ and $r=r_e$. For every $k$-set $S\subseteq X$, $G-e-S$ has no perfect matching by Tutte's theorem, since deleting $X\setminus S$ leaves $r+2$ odd components. Thus every perfect matching of $G-S$ contains $e$ (see also~\cite[Lemma~3.1]{GL}). If $|X_e\cap X_f|\ge k$, choose a $k$-set $S\subseteq X_e\cap X_f$. Then every perfect matching of $G-S$ contains both $e$ and $f$, a contradiction. This proves (i).

For (ii), let $m=|\D|$. Suppose first that $r=0$. Let $C\in\C_e$. By~\eqref{odd}, $C$ contains exactly one end of $e$. If some $x\in X$ has no neighbor in $C$, then $|N_G(C)|\le |X|-1+1=k$. Since $N_G(C)$ separates $C$ from $x$, the $k$-connectivity of $G$ gives $|N_G(C)|=k$. Now $C$ is an odd component of $G-N_G(C)$, a contradiction.

Suppose that $r\ge1$ and that~\eqref{neigh} fails. Choose $W\subseteq X\setminus N_{G,X}(\D)$ with $|W|=r-\min\{r,m\}+1$. Let $X'=X\setminus W$. Then $k\le |X'|<|X|$. Each member of $\D$ is still an odd component of $G-e-X'$. Hence
\[
o(G-e-X')\ge m>\min\{r,m\}-1=|X'|-k,
\]
contrary to the choice of $X$.
\end{proof}

\noindent\textbf{Remark.}
For $r_e>0$, form a bipartite graph with parts $\C_e$ and $X_e$ by joining $C$ to $x$ if $x\in N_G(C)$. By Hall's theorem~\cite{Hall}, \eqref{neigh} implies that any $r_e$ members of $\C_e$ can be matched to $X_e\setminus S$ for every $k$-set $S\subseteq X_e$. Conversely, extend any $\D$ with $1\le|\D|\le r_e$ to $r_e$ members and choose $S$ to contain as many vertices of $N_{G,X_e}(\D)$ as possible. Then $|\D|\le |N_{G,X_e}(\D)\setminus S|$, which gives~\eqref{neigh}. For $|\D|>r_e$, apply this to an $r_e$-element subfamily.

\section{Proof of Theorem~\ref{cycle}}
Let $H$ be a $(k+1)$-connected graph. For an edge $e=uv$, let $X$ be a set of vertices and $\C$ a family of components of $H-e-X$. We shall consider pairs $(X,\C)$ satisfying
\begin{equation}\label{cond}
\begin{gathered}
X\subseteq V(H)\setminus\{u,v\},\quad r=|X|-k\ge0,\quad |\C|=r+2,\\
u\text{ and }v\text{ belong to distinct members of }\C,\\
|N_{H,X}(\D)|\ge k+\min\{r,|\D|\}\quad(\emptyset\ne\D\subseteq\C).
\end{gathered}
\end{equation}
We do not require $\C$ to contain all components of $H-e-X$. If $H$ is $k$-factor-critical and $H-e$ is not, then $(X_e,\C_e)$ satisfies~\eqref{cond} by~\eqref{odd} and Lemma~\ref{exp}.

\begin{lem}\label{bridge}
Let $H$ be a $(k+1)$-connected graph and $e\in E(H)$. If $H-e$ is not $(k+1)$-connected, then there exists a pair $(X,\C)$ satisfying~\eqref{cond} with $r=0$.
\end{lem}
\begin{proof}
Choose $X$ with $|X|\le k$ such that $H-e-X$ is disconnected. Since $H-X$ is connected, $e$ is a cut edge of $H-X$. If $|X|<k$, then $H-X$ is 2-connected, a contradiction. Thus $|X|=k$. Let $\C$ consist of the two components of $H-e-X$. If some $x\in X$ has no neighbor in a component $C\in\C$, then $N_H(C)$ separates $C$ from $x$ and $|N_H(C)|\le k$, a contradiction.
\end{proof}

\begin{lem}\label{comparison}
Let $e=uv$ and $f=uw$ be two distinct edges of a $(k+1)$-connected graph $H$ with $d_H(u)\ge k+2$. Let $(X,\C_e)$ and $(Y,\C_f)$ satisfy~\eqref{cond} for $e$ and $f$, respectively. Put $r=|X|-k$ and $s=|Y|-k$. Suppose that
\begin{equation}\label{inter}
|X\cap Y|\le k-1\quad\text{or}\quad\min\{r,s\}=0.
\end{equation}
Let $A,B$ be the components of $H-e-X$ containing $u,v$, respectively, and let $D,E$ be the components of $H-f-Y$ containing $u,w$, respectively. Then
\begin{equation}\label{decr}
|E|+s<|A|+r.
\end{equation}
\end{lem}
\begin{proof}
Let $\R$ and $\Q$ denote the families of \emph{all} components of $H-e-X$ and $H-f-Y$, respectively. Let $Z=X\cap Y$, $d=k-|Z|$, $x_Q=|X\cap Q|$ for $Q\in\Q$ and $y_R=|Y\cap R|$ for $R\in\R$. By~\eqref{inter}, $d\ge0$. Clearly,
\begin{equation}\label{sum}
\sum_{Q\in\Q}x_Q=r+d,\qquad \sum_{R\in\R}y_R=s+d.
\end{equation}
Since $uv\in E(H-f)$ and $uw\in E(H-e)$, we have
\begin{equation}\label{vw}
v\in D\cup Y,\qquad w\in A\cup X.
\end{equation}

\claim{1}We have
\begin{align}
 x_D+y_A&\ge d,\label{ad}\\
 x_Q+y_R&\ge d+1\quad\text{if }R\ne A,\ Q\ne D\text{ and }R\cap Q\ne\emptyset.\label{rq}
\end{align}
For $R\in\R$ and $Q\in\Q$, let $S(R,Q)=Z\cup(X\cap Q)\cup(Y\cap R)$. Each neighbor of $R\cap Q$ in $H-\{e,f\}$ outside $R\cap Q$ belongs to $S(R,Q)$, since it belongs to both $R\cup X$ and $Q\cup Y$.

If $A\cap D=\{u\}$, then $k+2\le d_H(u)\le |Z|+x_D+y_A+2$. Otherwise, $S(A,D)\cup\{u\}$ separates $(A\cap D)\setminus\{u\}$ from $v$, as $v\in B\setminus X$ and neither $e$ nor $f$ has an end in $(A\cap D)\setminus\{u\}$. By Menger's theorem~\cite{Menger}, $|Z|+x_D+y_A+1\ge k+1$. This proves~\eqref{ad}. For $R,Q$ as in~\eqref{rq}, none of $u,v,w$ belongs to $R\cap Q$ by~\eqref{vw}. Thus $S(R,Q)$ separates $R\cap Q$ from $u$, which proves~\eqref{rq}.

Let $\R_0=\{R\in\C_e\setminus\{A\}:R\cap Y=\emptyset\}$ and
$\Q_0=\{Q\in\C_f\setminus\{D\}:Q\cap X=\emptyset\}$. Put $a=|\R_0|$ and $b=|\Q_0|$. By~\eqref{vw}, no member of $\R_0$ contains an end of $f$. Thus each member of $\R_0$ is contained in a unique member of $\Q$. Similarly, each member of $\Q_0$ is contained in a unique member of $\R$. Let
\[
 a_Q=|\{R\in\R_0:R\subseteq Q\}|,\qquad b_R=|\{Q\in\Q_0:Q\subseteq R\}|.
\]
If $a_Q>0$, all neighbors in $X\setminus Y$ of the union of these $a_Q$ components belong to $Q$, since the corresponding edges remain in $H-f-Y$. By~\eqref{cond}, $|Z|+x_Q\ge k+\min\{r,a_Q\}$. By symmetry, we obtain
\begin{align}
x_Q&\ge d+\min\{r,a_Q\} &&\text{if }a_Q>0,\label{aq}\\
y_R&\ge d+\min\{s,b_R\} &&\text{if }b_R>0.\label{br}
\end{align}

Suppose that $a=r+1$. If $a_Q>0$ for at least two members of $\Q$, then each $a_Q\le r$. Summing~\eqref{aq} gives $r+d\ge 2d+r+1$, a contradiction. Thus all members of $\R_0$ are contained in one component, which must be $D$ since $B\in\R_0$ and $v\in B\cap D$. By~\eqref{aq} and~\eqref{sum}, $x_D=d+r$. Hence $X\setminus Y\subseteq D$ and $b=s+1$. Similarly, $b=s+1$ implies that all members of $\Q_0$ are contained in $A$, $Y\setminus X\subseteq A$ and $a=r+1$. In either case $\{u\}, E$ and $Y\setminus X$ are pairwise disjoint subsets of $A$. Thus $|A|\ge 1+|E|+s+d$, as desired.

If $d=0$, then $r=0$ or $s=0$ by~\eqref{inter}. Hence $X\subseteq Y$ or $Y\subseteq X$, which implies $b=s+1$ or $a=r+1$, respectively. We may therefore assume that
\begin{equation}\label{reduce}
 d\ge1,\qquad a\le r,\qquad b\le s.
\end{equation}

\claim{2}For any $R\in\R\setminus\{A\}$ and $Q\in\Q\setminus\{D\}$, $R\cap Q=\emptyset$.

For $Q\ne D$, let $\epsilon_Q=1$ if $Q\in\C_f$ and $Q\cap X\ne\emptyset$, and let $\epsilon_Q=0$ otherwise. Similarly, for $R\ne A$, let $\eta_R=1$ if $R\in\C_e$ and $R\cap Y\ne\emptyset$, and let $\eta_R=0$ otherwise. Then
\[
\sum_{Q\ne D}\epsilon_Q=s+1-b,\qquad\sum_{R\ne A}\eta_R=r+1-a.
\]
Let
\[
P=\sum_{Q\ne D}(x_Q-a_Q-\epsilon_Q),\quad
L=\sum_{R\ne A}(y_R-b_R-\eta_R),\quad
\sigma=x_D+y_A-d-a_D-b_A.
\]
Here and below the sums are taken over $\Q\setminus\{D\}$ and $\R\setminus\{A\}$, respectively. If $a_Q=0$, then $x_Q\ge\epsilon_Q$. If $a_Q>0$, then $a_Q\le r$ and hence by~\eqref{aq},
\begin{equation}\label{sur}
x_Q-a_Q-\epsilon_Q\ge d-1\ge0.
\end{equation}
Similarly, each summand of $L$ is nonnegative and is at least $d-1$ if $b_R>0$. Moreover, $\sigma\ge0$. Indeed, if $a_D=b_A=0$, this follows from~\eqref{ad}. Otherwise apply~\eqref{aq} when $a_D>0$ and~\eqref{br} when $b_A>0$, using~\eqref{reduce}.

Since $\sum_{Q\in\Q}a_Q=a$ and $\sum_{R\in\R}b_R=b$, by~\eqref{sum} we have
\begin{equation}\label{identity}
P+L+\sigma=(r+d)+(s+d)-a-b-(s+1-b)-(r+1-a)-d=d-2.
\end{equation}
Thus $d\ge2$. If $a_Q>0$ for some $Q\ne D$, then $P\ge d-1$ by~\eqref{sur}, contrary to~\eqref{identity}. Similarly, $b_R=0$ for each $R\ne A$. Hence $a_D=a$ and $b_A=b$. For $R\ne A$ and $Q\ne D$, we have
\[
x_Q+y_R\le P+L+\epsilon_Q+\eta_R\le d.
\]
By~\eqref{rq}, $R\cap Q=\emptyset$. This proves Claim~2.

By Claim~2, $E\subseteq A\cup X$. Among the $s+1-b$ members of $\C_f\setminus\{D\}$ meeting $X$, at least $s-b$ are distinct from $E$. Since $x_D+y_A=d+a+b+\sigma$, we have
\[
x_E\le r+d-x_D-(s-b)\le r+y_A-s.
\]
Note that $\{u\},A\cap E$ and $A\cap Y$ are pairwise disjoint subsets of $A$. It follows that
\[
|E|+s=|A\cap E|+x_E+s\le |A\cap E|+y_A+r\le |A|-1+r.\qedhere
\]
\end{proof}

\begin{rem}
For $r,s>0$, we cannot replace $|X\cap Y|\le k-1$ in~\eqref{inter} by $|X\cap Y|\le k$. Let $H$ be the join of a clique on a $k$-set $Z$ and the graph on $\{u,v,w,x,y,z\}$ with edge set $\{uv,uw,vw,vx,wy,vz,wz\}$. Then $H$ is $(k+1)$-connected, since deleting at most $k$ vertices leaves a universal vertex of $Z$ or the connected graph $H-Z$. Also $d_H(u)=k+2$. Let $e=uv$, $f=uw$, $X=Z\cup\{w\}$ and $Y=Z\cup\{v\}$. The components of $H-e-X$ are $\{u\},\{v,x,z\},\{y\}$, and those of $H-f-Y$ are $\{u\},\{w,y,z\},\{x\}$. Taking all components in each family gives~\eqref{cond}, since each vertex of the corresponding deleted set has a neighbor in every component. However, $|X\cap Y|=k$ and $|E|+s=4>2=|A|+r$.
\end{rem}

\begin{lem}\label{forest}
Let $J$ be a subgraph of a $(k+1)$-connected graph $H$ with $d_H(v)\ge k+2$ for each $v\in V(J)$. For every $e\in E(J)$, fix a pair $(X_e,\C_e)$ satisfying~\eqref{cond}. If~\eqref{inter} holds for any two distinct incident edges of $J$, then $J$ is a forest.
\end{lem}
\begin{proof}
Suppose, to the contrary, that $v_0v_1\cdots v_{\ell-1}v_0$ is a cycle of $J$. Let $e_i=v_iv_{i+1}$ and let $C_i$ be the component of $H-e_i-X_{e_i}$ containing $v_{i+1}$, where the subscripts are taken modulo $\ell$. Put $r_i=|X_{e_i}|-k$. Applying Lemma~\ref{comparison} to $e_{i-1}$ and $e_i$ with common end $v_i$, we obtain
\[
|C_i|+r_i<|C_{i-1}|+r_{i-1}\qquad (0\le i\le\ell-1).
\]
Summing the above inequalities gives a contradiction.
\end{proof}
\begin{proof}[Proof of Theorems~\ref{cycle} and~\ref{local}(i)]
Let $J$ be the spanning subgraph of $G[U_k(G)]$ consisting of all edges $e$ for which $G-e$ fails to be $(k+1)$-connected or fails to be $k$-factor-critical. In the former case choose the pair given by Lemma~\ref{bridge}. Otherwise choose $(X_e,\C_e)$ as in Section~2. In both cases~\eqref{cond} holds. For two incident edges, either one of the chosen sets has size $k$ or Lemma~\ref{exp}(i) applies. Thus~\eqref{inter} holds. By Lemma~\ref{forest}, $J$ is a forest, proving Theorem~\ref{cycle}. If $G$ is minimally $k$-factor-critical, then $J=G[U_k(G)]$.
\end{proof}

\section{Proof of Theorem~\ref{local}(ii)}
Let $G$ be a minimally $k$-factor-critical graph with $\kappa(G)=k$. Choose $T$ and $F$ as in Theorem~\ref{local}(ii) and put $O=V(G)\setminus(F\cup T)$. Since $G-T$ has a perfect matching, each component of $G-T$ has even order. Moreover, by the $k$-connectivity of $G$, each component of $G-T$ has neighborhood $T$. Thus $|O|\ge|F|\ge2$ and $e_G(F,O)=0$. For any nonempty proper subset $P$ of $F$, we have
\begin{equation}\label{small}
|N_G(P)|\ge k+1.
\end{equation}
Indeed, $N_G(P)$ separates $P$ from $O$. If $|N_G(P)|=k$, then $G-N_G(P)$ has a component contained in $P$, contrary to the choice of $F$.

Let $H$ be obtained from $G[F\cup T]$ by adding all missing edges in $T$. Note that $d_H(v)=d_G(v)$ for every $v\in F$.
\begin{lem}\label{completion}
$H$ is $(k+1)$-connected and $k$-factor-critical.
\end{lem}
\begin{proof}
Suppose that $H-Z$ is disconnected for some $Z\subseteq V(H)$ with $|Z|\le k$. Since $H[T]$ is complete, some component $P$ of $H-Z$ is contained in $F$. Thus $N_G(P)=N_H(P)\subseteq Z$. By~\eqref{small}, $P=F$. Hence $T=N_G(F)\subseteq Z$ and $Z=T$. This contradicts the connectivity of $G[F]$.

Let $S$ be a $k$-subset of $V(H)$ and $M$ a perfect matching of $G-S$. Let $W$ be the set of vertices in $T\setminus S$ matched to vertices of $O$ by $M$. Since $e_G(F,O)=0$, we have $|W|=|O|-2|M\cap E(G[O])|$. Thus $|W|$ is even. The edges of $M$ with both ends in $F\cup T$, together with a perfect matching of $H[W]$, form a perfect matching of $H-S$. Here we allow the empty matching when $W=\emptyset$.
\end{proof}

\begin{lem}\label{transfer}
Let $e=uv\in E(G[F])$ and let $X$ be any set of minimum cardinality subject to $|X|\ge k$ and $o(G-e-X)>|X|-k$. If $H-e$ is $(k+1)$-connected, then $X\subseteq F\cup T$ and
\[
o(H-e-X)=o(G-e-X)=|X|-k+2.
\]
Moreover, $C\mapsto C\cap(F\cup T)$ is a bijection between the odd components of $G-e-X$ and those of $H-e-X$. The latter family, together with $X$, satisfies~\eqref{cond} in $H$.
\end{lem}
\begin{proof}
Suppose that $H-e$ is $(k+1)$-connected. Let $r=|X|-k$. By~\eqref{odd}, $G-e-X$ has exactly $r+2$ odd components, two of which contain $u$ and $v$, respectively. Let
\[
p=|X\cap F|,\qquad q=|X\cap O|,\qquad d=|T\setminus X|.
\]
Then
\begin{equation}\label{pq}
p+q=d+r.
\end{equation}
If $p=0$, then $u$ and $v$ belong to different components of $G[F]-e=H-e-T$, a contradiction. Since $u,v\notin X$, we have $1\le p\le |F|-2$.

\claim{1}$q=0$.

Suppose, to the contrary, that $q>0$. Let $D_1,\ldots,D_t$ be all the components of $G-e-X$, where $u\in D_1$ and $v\in D_2$. For each $i\in[t]=\{1,\ldots,t\}$, let $F_i=D_i\cap F$, $O_i=D_i\cap O$ and $x_i=|D_i\cap T|$. Then $\sum_{i=1}^t x_i=d$. We first show that
\begin{align}
x_j&\ge d-q &&\text{if }O_j\ne\emptyset,\label{oj}\\
x_i&\ge d-p+1 &&\text{if }i\in\{1,2\}.\label{fi}
\end{align}
If $O_j\ne\emptyset$, then $N_G(O_j)\subseteq (X\cap O)\cup(X\cap T)\cup(D_j\cap T)$. Since this set separates $O_j$ from $F$ in $G$, we have $k\le q+k-d+x_j$, proving~\eqref{oj}. For $i=1,2$,
\[
N_{H-e}(F_i)\subseteq (X\cap F)\cup(X\cap T)\cup(D_i\cap T).
\]
The set on the right separates $u$ from $v$ in $H-e$, since it contains neither $u$ nor $v$ and $F_i$ contains exactly one of them. Hence $k+1\le p+k-d+x_i$, proving~\eqref{fi}.

Let $m$ and $h$ denote the numbers of odd components of $G-e-X$ contained in $F$ and $O$, respectively. Each of the remaining $r+2-m-h$ odd components contains a vertex of $T\setminus X$. Thus
\begin{equation}\label{mh}
m+h\ge r+2-d.
\end{equation}
If $m>0$, then all neighbors in $X$ of the union of these $m$ components lie in $X\cap(F\cup T)$. By Lemma~\ref{exp}(ii), $p+k-d\ge k+\min\{r,m\}$. Since $q>0$, we have $p<d+r$ by~\eqref{pq}, and hence $m<r$. Similarly, if $h>0$, then $h<r$ as $p>0$. Consequently,
\begin{equation}\label{mh2}
m>0\ \Longrightarrow\ p\ge d+m,\qquad h>0\ \Longrightarrow\ q\ge d+h.
\end{equation}
If $m,h>0$, then $p+q\ge 2d+m+h\ge d+r+2$, contrary to~\eqref{pq}.

\medskip\noindent\textbf{Case 1.} $m>0$ and $h=0$.

By~\eqref{pq}, \eqref{mh} and~\eqref{mh2}, $p\ge d+m\ge r+2$ and $q\le r-m$. Since $|O|\ge|F|>p>q$, there exists $j$ with $O_j\ne\emptyset$. At least $r+1-m$ odd components distinct from $D_j$ meet $T\setminus X$, even if $D_j$ is even. By~\eqref{oj},
\[
d-r+m\le d-q\le x_j\le d-(r+1-m),
\]
a contradiction.

\medskip\noindent\textbf{Case 2.} $m=0$ and $h>0$.

By~\eqref{pq} and~\eqref{mh2}, $p\le r-h$. At least $r+1-h$ odd components distinct from $D_1$ meet $T\setminus X$. By~\eqref{fi},
\[
d-r+h+1\le d-p+1\le x_1\le d-(r+1-h),
\]
a contradiction.

\medskip\noindent\textbf{Case 3.} $m=h=0$.

In this case each odd component meets $T\setminus X$. For any two distinct indices $i,j$, at least $r$ odd components are distinct from both $D_i$ and $D_j$. Hence
\begin{equation}\label{pair}
x_i+x_j\le d-r\qquad (i\ne j).
\end{equation}
By~\eqref{fi} and~\eqref{pair},
\[
d-r\ge x_1+x_2\ge 2(d-p+1)=d-r+q-p+2.
\]
Thus $q\le p-2<|F|\le |O|$. Choose $j$ with $O_j\ne\emptyset$ and $i\in\{1,2\}\setminus\{j\}$. By~\eqref{oj}, \eqref{fi} and~\eqref{pair},
\[
d-r\ge x_i+x_j\ge (d-p+1)+(d-q)=d-r+1,
\]
a contradiction. This completes the proof of Claim~1.

By Claim~1, $X\subseteq F\cup T$. If $T\subseteq X$, all components of $G[O]$ are even components of $G-e-X$, and deleting $O$ leaves the odd components unchanged. Suppose that $T\setminus X\ne\emptyset$. Since each component of $G[O]$ has neighborhood $T$ in $G$, $O\cup(T\setminus X)$ is contained in one component $C^*$ of $G-e-X$. For any two vertices in $C^*\setminus O$, take a path joining them in $C^*$. Replacing each subpath through $O$ with ends in $T\setminus X$ by the edge joining its ends gives a path in $H-e-X$. Thus $C^*\setminus O$ is connected. All added edges surviving the deletion of $X$ have both ends in $C^*\setminus O$, and $|O|$ is even. Hence $C^*\setminus O$ has the same parity as $C^*$ and all other components are unchanged. This proves the bijection and the equality of the odd component counts.

Finally, for each odd component $C$ of $G-e-X$, put $C'=C\cap(F\cup T)$. Then $X\cap N_G(C)\subseteq X\cap N_H(C')$. Indeed, if $x\in X$ has a neighbor in $C$ but none in $C'$ in $G$, then $x\in T$ and $C$ meets $O$. Thus $T\setminus X\ne\emptyset$ and $C=C^*$, so $x$ is adjacent in $H$ to every vertex of $T\setminus X\subseteq C'$. The conclusion follows from Lemma~\ref{exp}(ii), since $u$ and $v$ still belong to distinct odd components.
\end{proof}

\begin{proof}[Proof of Theorem~\ref{local}(ii)]
Suppose that $G[F\cap U_k(G)]$ contains a cycle $C$. Since $d_H(v)=d_G(v)$ for every $v\in F$, $C$ is a cycle of $H[U_k(H)]$. By Lemma~\ref{completion} and Theorem~\ref{cycle}, there exists an edge $e$ of $C$ such that $H-e$ is $(k+1)$-connected and $k$-factor-critical. By the minimality of $G$, $G-e$ is not $k$-factor-critical. Choose $X$ as in Lemma~\ref{transfer}. Then $X\subseteq V(H)$ and $o(H-e-X)=|X|-k+2$, contrary to~\eqref{tutte} for $H-e$.
\end{proof}

\section{Proof of Theorem~\ref{degree}}
Let $G$ be a graph satisfying the hypotheses of Theorem~\ref{degree}. Let $L$ be the set of vertices of degree $k+1$ and let $U=U_k(G)$. Write $\ell=|L|$, $h=|U|=n-\ell$ and $a=|E(G[L])|$. Let $c$ be the number of components of $G[U]$, where $c=0$ if $U=\emptyset$.
\begin{prop}\label{count}
With the above notation, we have
\begin{equation}\label{deg}
(2k+1)\ell=kn+2c+2a+\sum_{j\ge k+3}(j-k-2)n_j(G).
\end{equation}
\end{prop}
\begin{proof}
By Theorem~\ref{cycle} and the hypothesis on $G$, $G[U]$ is a forest. Thus $|E(G[U])|=h-c$. Counting the edges between $L$ and $U$ in two ways, we obtain
\begin{align*}
(k+1)\ell-2a=e_G(L,U)&=\sum_{v\in U}d_G(v)-2(h-c)\\
&=kh+2c+\sum_{j\ge k+3}(j-k-2)n_j(G).
\end{align*}
Substituting $h=n-\ell$ gives~\eqref{deg}.
\end{proof}

\begin{proof}[Proof of Theorem~\ref{degree}]
If $U=\emptyset$, then $\ell=n$ and $k(1-n)+2\le0$ since $n\ge k+2$. Both inequalities follow. Suppose that $U\ne\emptyset$. Then $c\ge1$. By~\eqref{deg}, $(2k+1)\ell\ge kn+2$, with equality if and only if $G[U]$ is a tree, $L$ is independent and each vertex of $U$ has degree $k+2$ in $G$.

Since $\sum_{j\ge k+3}(j-k-2)n_j(G)\ge h-n_{k+2}(G)$, it follows from~\eqref{deg} that
\begin{equation}\label{second}
n_{k+2}(G)\ge(k+1)(h-\ell)+2c+2a.
\end{equation}
Let $I$ be a maximum independent set of $G$. As $\delta(G)\ge k+1$, we may choose a $k$-set $S\subseteq V(G)\setminus I$. Each perfect matching of $G-S$ matches the vertices of $I$ to distinct vertices outside $I$. Thus $2|I|\le n-k$. On the other hand, deleting one end of each edge of $G[L]$ leaves an independent set of order at least $\ell-a$. Hence
\begin{equation}\label{ind}
2a\ge 2\ell-n+k=\ell-h+k.
\end{equation}
Combining~\eqref{second} and~\eqref{ind}, we have
\[
n_{k+2}(G)\ge k(h-\ell+1)+2c\ge k(n-2\ell+1)+2.
\]
The last two assertions follow immediately.
\end{proof}

The following example shows that for fixed $k\ge2$, the smallest degree greater than $k+1$ can be arbitrarily large.
\begin{prop}
Let $m\ge k\ge2$. Then $G=\overline K_{k-1}\vee C_{2m+1}$ is a $(k+1)$-connected minimally $k$-factor-critical graph with degree set $\{k+1,2m+1\}$.
\end{prop}
\begin{proof}
Let $A=V(\overline K_{k-1})$ and $B=V(C_{2m+1})$. Clearly, $d_G(v)=2m+1$ for $v\in A$ and $d_G(v)=k+1$ for $v\in B$. Let $S$ be a set of at most $k$ vertices. If $A\setminus S\ne\emptyset$, then $G-S$ is connected since $B\setminus S\ne\emptyset$ and all edges between the two sets are present. Otherwise $|B\cap S|\le1$ and $G-S$ is connected.

Now assume that $|S|=k$ and put $b=|A\setminus S|$. Then $|B\cap S|=b+1$. Choose $x\in B\cap S$ and let $M$ be a perfect matching of $G[B]-x$. At most $b$ edges of $M$ meet $S\setminus\{x\}$. Choose $m-b$ edges of $M$ disjoint from $S$. These edges leave exactly $2m-b-2(m-b)=b$ vertices of $B\setminus S$ uncovered. Matching them to the vertices of $A\setminus S$ gives a perfect matching of $G-S$. Finally, each edge has an end of degree $k+1$, so deleting any edge destroys $k$-factor-criticality.
\end{proof}

\begin{rem}
For $k=1$, let $G$ consist of $t\ge4$ internally disjoint $(x,y)$-paths, one of length two and the others of length three. Then $G$ is 2-connected with degree set $\{2,t\}$. Let $xzy$ be the path of length two. If $x$ or $y$ is deleted, match $z$ to the other end. If $z$ is deleted, take a perfect matching of one path of length three. If an internal vertex of a path of length three is deleted, match the other internal vertex to its adjacent end and match $z$ to the remaining end. In each case, match the two internal vertices of every unused path of length three. Thus $G$ is factor-critical. Since every edge has an end of degree two, $G$ is minimally factor-critical.
\end{rem}

\section{Minimal bricks}
A 3-connected bicritical graph is called a \emph{brick}. A brick $G$ is \emph{minimal} if $G-e$ is not a brick for any $e\in E(G)$. Norine and Thomas~\cite{N} proved that every minimal brick has at least three cubic vertices and conjectured that every minimal brick of order $n$ has at least $cn$ cubic vertices for some absolute constant $c>0$. Feng~\cite[Theorem~1.2]{Feng} proved that every minimal brick of order $n$ has at least $2n/5$ cubic vertices. Taking $k=2$, we obtain the following result.
\begin{cor}
Let $G$ be a minimal brick of order $n$, $L$ the set of cubic vertices of $G$ and $U=V(G)\setminus L$. Let $a=|E(G[L])|$ and let $c$ be the number of components of $G[U]$. Then $G[U]$ is a forest and
\[
5|L|=2n+2c+2a+\sum_{j\ge5}(j-4)n_j(G).
\]
In particular,
\[
|L|\ge\left\lceil\frac{2n+2}{5}\right\rceil
\quad\text{and}\quad n_4(G)\ge 2(n-2|L|)+4.
\]
\end{cor}
\begin{proof}
By the minimality of $G$, deleting any edge destroys 3-connectivity or bicriticality. Thus the result follows from Theorem~\ref{cycle}, Proposition~\ref{count} and Theorem~\ref{degree} with $k=2$.
\end{proof}
Chen, Feng and Lu~\cite{CF} proved that every minimal brick contains two adjacent cubic vertices. Thus $a\ge1$. If $U\ne\emptyset$, then $c\ge1$, and hence by Corollary~6.1,
\[
|L|\ge\left\lceil\frac{2n+4}{5}\right\rceil.
\]
Clearly, this inequality also holds if $U=\emptyset$.

\section*{Declaration of generative AI use}
The proofs presented in this paper were developed by AI. The authors assume full responsibility for the manuscript, including the correctness of all proofs.

\end{document}